\documentclass[a4paper,10pt]{article}
\pdfoutput=1
\usepackage{hyperref}
\hypersetup{hypertexnames = false, bookmarksdepth = 2, bookmarksopen = true, colorlinks, linkcolor = black, citecolor = black, urlcolor = black, pdfstartview={XYZ null null 1}}

\usepackage{amsfonts}
\usepackage[fleqn, leqno]{amsmath}
\usepackage{amsthm}

\usepackage{zref-clever}
\zcsetup{cap}
\zcsetup{noabbrev}
\newcommand{\cref}[1]{\zcref{#1}}
\newcommand{\Cref}[1]{\zcref[S]{#1}}

\usepackage{booktabs}
\usepackage{colonequals}
\usepackage{enumitem}
\usepackage{fullpage}
\usepackage{mathtools}
\usepackage{parskip}
\usepackage{thmtools}
\usepackage{titlesec}
\titlespacing*{\section}{0pt}{2ex plus .5ex minus .2ex}{1ex plus .2ex}
\titlespacing*{\paragraph}{0pt}{2.5ex plus .5ex minus .2ex}{1em}
\usepackage{tikz-cd}
\usepackage{xparse}
\usepackage{xpatch}
\usepackage{xspace}

\usepackage[utf8]{inputenc}
\usepackage[T1]{fontenc}
\usepackage{libertine}
\usepackage[libertine]{newtxmath}
\usepackage[scaled=0.83]{beramono}
\usepackage{eucal}
\usepackage{microtype}
\usepackage{gitinfo2}

\usepackage[backend=biber, maxbibnames=99, datamodel=mrnumber, sortcites]{biblatex}

\DeclareFieldFormat{mrnumber}{%
  MR\addcolon\space
  \ifhyperref
    {\href{http://www.ams.org/mathscinet-getitem?mr=#1}{\nolinkurl{#1}}}
    {\nolinkurl{#1}}}

\renewbibmacro*{doi+eprint+url}{%
  \iftoggle{bbx:doi}
    {\printfield{doi}}
    {}%
  \newunit\newblock
  \printfield{mrnumber}%
  \newunit\newblock
  \iftoggle{bbx:eprint}
    {\usebibmacro{eprint}}
    {}%
  \newunit\newblock
  \iftoggle{bbx:url}
    {\usebibmacro{url+urldate}}
    {}}

\DeclareSourcemap{
  \maps[datatype=bibtex]{
    \map{
      \step[fieldset=issn, null]
    }
  }
}
\xpretobibmacro{bib+doi+url}
  {\iffieldundef{doi}
     {}
     {\clearfield{url}}}
  {}{}

\xpretobibmacro{cite+doi+url}
  {\iffieldundef{doi}
     {}
     {\clearfield{url}}}
  {}{}

\makeatletter
\renewcommand\thmt@autorefsetup{%
  \@xa\def\csname\thmt@envname autorefname\@xa\endcsname\@xa{\thmt@thmname}%
}
\patchcmd\@thm
  {\@topsepadd \thm@postskip}
  {\advance\thm@postskip-\parskip \@topsepadd \thm@postskip}
  {}{\typeout{Couldn't patch \string\@thm for parskip}}
\AddToHook{env/proof/end}{\advance\@topsepadd-\parskip}
\makeatother

\declaretheoremstyle[spaceabove = 3pt, spacebelow = 3pt, bodyfont = \itshape]{theorem}
\declaretheoremstyle[spaceabove = 3pt, spacebelow = 3pt]{remark}

\declaretheorem[style=theorem]{theorem}

\declaretheorem[style=theorem, sibling=theorem]{lemma}

\declaretheorem[style=remark, sibling=theorem]{remark}

\declaretheorem[style=theorem, numberwithin=section, title=Theorem]{alphatheorem}

\declaretheorem[style=theorem, sibling=alphatheorem, title=Corollary]{alphacorollary}

\AddToHook{env/theorem/begin}{\zcsetup{countertype={theorem=theorem}}}
\AddToHook{env/corollary/begin}{\zcsetup{countertype={theorem=corollary}}}
\AddToHook{env/lemma/begin}{\zcsetup{countertype={theorem=lemma}}}
\AddToHook{env/proposition/begin}{\zcsetup{countertype={theorem=proposition}}}
\AddToHook{env/definition/begin}{\zcsetup{countertype={theorem=definition}}}
\AddToHook{env/example/begin}{\zcsetup{countertype={theorem=example}}}
\AddToHook{env/remark/begin}{\zcsetup{countertype={theorem=remark}}}
\AddToHook{env/alphatheorem/begin}{\zcsetup{countertype={alphatheorem=alphatheorem}}}
\AddToHook{env/alphaconjecture/begin}{\zcsetup{countertype={alphatheorem=alphaconjecture}}}
\AddToHook{env/alphacorollary/begin}{\zcsetup{countertype={alphatheorem=alphacorollary}}}
\AddToHook{env/alphaproposition/begin}{\zcsetup{countertype={alphatheorem=alphaproposition}}}

\zcRefTypeSetup{alphatheorem}{Name-sg=Theorem,name-sg=theorem,Name-pl=Theorems,name-pl=theorems}
\zcRefTypeSetup{alphaconjecture}{Name-sg=Conjecture,name-sg=conjecture,Name-pl=Conjectures,name-pl=conjectures}
\zcRefTypeSetup{alphacorollary}{Name-sg=Corollary,name-sg=corollary,Name-pl=Corollaries,name-pl=corollaries}
\zcRefTypeSetup{alphaproposition}{Name-sg=Proposition,name-sg=proposition,Name-pl=Propositions,name-pl=propositions}

\zcRefTypeSetup{enumi}{refbounds={,\textup{(},\textup{)},}}

\setlist[enumerate]{font=\normalfont}

\DeclareMathOperator\Mat{Mat}
\mathchardef\mhyphen="2D

\usepackage{xpatch}

\makeatletter
\patchcmd\blx@bblinput{\blx@blxinit}
                      {\blx@blxinit
                      }{}{\fail}
\makeatother

\title{Division algebras of degree 5 are cyclic}
\author{Pieter Belmans \and Michel Van den Bergh}

\begin{document}
\maketitle

\begin{abstract}
  We prove that every central division algebra of degree~5 is cyclic.
  More precisely, we construct a noncentral element whose fifth power is central,
  which is sufficient by Albert's cyclicity criterion.
\end{abstract}

The cyclicity problem for division algebras of prime degree,
raised by Albert,
is a foundational problem in the theory of division algebras.
Amitsur phrases it as \cite[Problem~7]{MR0685935}:
\begin{quote}
  \it
  Does there exist a division algebra of prime degree which is not a crossed product (i.e., cyclic)?
\end{quote}
The more recent survey by Auel--Brussel--Garibaldi--Vishne
includes it as \cite[Problem~1.1]{MR2785502}
and describes it as ``perhaps the most important open problem in the theory of central simple algebras''.

Division algebras of degree~2 are quaternion algebras,
and Wedderburn proved cyclicity in degree~3 in 1921 \cite[\S5]{MR1501164}.
In degree~4, Albert proved in 1929 that all division algebras are crossed products \cite[Theorem~IX]{MR1501481},
although some are not cyclic.
Famously, Amitsur constructed non-crossed products in every degree~$n$ with~$8\mid n$
or~$p^2\mid n$ for an odd prime~$p$ \cite[Theorem~5]{MR0318216}.

Thus,
all prime degree cases except degrees~2 and~3,
and in particular the case~$p=5$ of the cyclicity problem,
remained open,
with partial progress in \cite{MR0732118,MR1489907}.
The following theorem settles it fully in degree~5.

\begin{alphatheorem}
  \label{theorem:main}
  Let~$D$ be a central division algebra of degree~5 over a field~$F$.
  Then there exists an~$x\in D\setminus F$
  for which~$x^5\in F$.
  Hence,
  $D$ contains a maximal subfield that is cyclic Galois of degree~5 over~$F$,
  and~$D$ is a cyclic algebra over~$F$.
\end{alphatheorem}

The cyclicity assertion follows from Albert's criterion,
recalled in~\cref{lemma:albert-cyclicity}.
We now describe two corollaries.

\paragraph{Essential dimension}
The essential dimension of an algebraic group~$G$ measures the number of parameters needed to define~$G$-torsors over arbitrary field extensions.
The survey~\cite[Problem~6.2(2)]{MR2785502} asks for the value of~$\operatorname{ed}_F(\operatorname{PGL}_5)$.
The lower bound is~2 (cf.~\cite[Lemma~9.4(a)]{MR1780933}),
while the previously known upper bound was~6 \cite[Theorem~1.1]{MR2009442}.
We can settle the question completely now.
\begin{alphacorollary}
  \label{corollary:essential-dimension}
  Let~$F$ be a field.
  Then~$\operatorname{ed}_F(\operatorname{PGL}_5)$ equals~2 if~$T^2+T-1$ has a root in~$F$,
  and~3 otherwise.
\end{alphacorollary}
For~$\operatorname{char}F\neq5$, combine~\cref{theorem:main} with~\cite[Proposition~6.6]{MR2785502}
and~\cite[Corollary~7.9]{MR2029168}.
In characteristic~5, two-parameter Artin--Schreier symbols give the upper bound~2.

\paragraph{Brauer groups of surfaces}
Combining~\cref{theorem:main} with the period--index theorem of de Jong \cite[Theorem]{MR2060023}
(resp.~Lieblich \cite[Theorem~4.2.2.3]{MR2388554} for positive characteristic)
gives the following consequence.
\begin{alphacorollary}
  \label{corollary:surface-brauer-classes}
  Let~$F$ be the function field of a surface over an algebraically closed field.
  Every class in~$\operatorname{Br}(F)[5]$ is represented by a symbol algebra of degree~5.
\end{alphacorollary}
Indeed, every nonzero such class has index~5,
so~\cref{theorem:main} gives a symbol
(which we take of Artin--Schreier type in characteristic~5).

\paragraph{AI disclosure}
Our original aim was to construct a \emph{non-cyclic} division algebra of degree~$5$.
We used large language models to write code and develop mathematical arguments that narrowed the search space.
Combining our own ideas with suggestions by the LLMs,
we found the construction of the element~$x$ used in \cref{theorem:main}.
LLMs were subsequently used for copyediting and proofreading.

\paragraph{Acknowledgements}
P.B.~was partially supported by NWO (\href{https://doi.org/10.61686/RZKLF82806}{\texttt{doi:10.61686/RZKLF82806}}).

\section*{The proof}
We only use standard tools from the theory of central simple algebras,
which can all be found in, e.g., the earlier chapters of Saltman's textbook~\cite{MR1692654}.
Our goal is to apply the following classical result \cite[Chapter~XI, \S4]{MR0123587}.
\begin{lemma}[Albert's cyclicity criterion]
  \label{lemma:albert-cyclicity}
  Let~$D$ be a central division algebra of prime degree~$p$ over a field~$F$.
  Then~$D$ is cyclic if and only if there exists an~$x\in D\setminus F$
  such that~$x^p\in F$.
\end{lemma}

\paragraph{Division algebras of odd degree}
Let~$D$ be a central division algebra of odd degree~$n>1$ over a field~$F$,
and let~$K\colonequals F[u]\subset D$ be a separable maximal subfield.
Let~$E$ be the normal closure of~$K/F$.
Fix a splitting representation~$D\otimes_F E\cong \Mat_n(E)$
in which~$K\otimes_F E$ is the diagonal algebra.
For~$x\in D$, write~$x_{ij}\in E$ for its matrix entries.
The group~$\operatorname{Gal}(E/F)$ permutes the indices through its action on the embeddings of~$K$ into~$E$.

We will need the following consequence of Rowen's normalization theorem for Brauer factor sets \cite[\S1, Theorem~4]{MR0732118}.
We give a direct proof, to keep the paper fully self-contained.
\begin{lemma}
  \label{lemma:normalized-element}
  There exists an element~$v\in D$ whose matrix entries satisfy
  \begin{equation}\label{equation:normalized-element-entries}
    v_{ii}=1,
    \qquad
    v_{ij}v_{ji}=1
    \qquad (i,j=1,\ldots,n).
  \end{equation}
\end{lemma}

\begin{proof}
  Each coordinate map~$D\to E$,~$x\mapsto x_{ij}$ is nonzero,
  since~$D$ spans~$\Mat_n(E)$ over~$E$.
  The field~$F$ is infinite by Wedderburn's theorem on finite division rings.
  A finite union of proper~$F$-linear subspaces cannot cover~$D$,
  so there exists an element~$w\in D$ with~$w_{ij}\neq0$ for all~$i,j$.

  Put~$h\colonequals(n+1)/2$ and define a rational self-map~$\Phi\colon\Mat_n(E)\dashrightarrow\Mat_n(E)$ by
  \begin{equation}\label{equation:normalized-element-construction}
    \Phi(M)_{ij}
    \colonequals\left(\frac{M_{ij}}{M_{ji}}\right)^h
    \prod_{k=1}^n\frac{M_{jk}}{M_{ik}},
  \end{equation}
  for~$M\in\Mat_n(E)$ with all entries nonzero.
  Set~$v\colonequals\Phi(w)$.
  The identities in~\eqref{equation:normalized-element-entries} follow by cancellation.
  It remains to show that~$v\in D$.

  For~$\sigma\in\operatorname{Gal}(E/F)$, let~$\widetilde\sigma$ be the~$\sigma$-semilinear automorphism of~$\Mat_n(E)$
  induced by~$1\otimes\sigma$.
  It fixes~$K$ pointwise and preserves the diagonal algebra~$K\otimes_F E$,
  so it permutes its primitive idempotents.
  Their labeling by the embeddings of~$K$ gives~$\widetilde\sigma(e_{ii})=e_{\sigma(i),\sigma(i)}$.
  Hence~$\widetilde\sigma(e_{ij})$ lies in the one-dimensional space~$Ee_{\sigma(i),\sigma(j)}$,
  and the matrix-unit relations give
  \begin{equation}\label{equation:galois-action-on-matrix-units}
    \widetilde\sigma(e_{ij})
    =\frac{\mu_i}{\mu_j}e_{\sigma(i),\sigma(j)}
    \qquad (\mu_i\in E^\times).
  \end{equation}
  Indeed, if the coefficient of~$e_{\sigma(i),\sigma(j)}$ is~$\lambda_{ij}$,
  the matrix-unit relations give~$\lambda_{ij}\lambda_{jk}=\lambda_{ik}$,
  so we can take~$\mu_i\colonequals\lambda_{i1}$,
  where one should keep in mind that the scalars~$\mu_i$ depend on~$\sigma$.
  Since~$D$ is the fixed algebra of these semilinear automorphisms,
  a matrix~$M\in\Mat_n(E)$ lies in~$D$ exactly when
  \begin{equation}\label{equation:galois-descent-criterion}
    M_{\sigma(i),\sigma(j)}
    =\frac{\mu_i}{\mu_j}\sigma(M_{ij})
    \qquad (\sigma\in\operatorname{Gal}(E/F),\ i,j=1,\ldots,n).
  \end{equation}

  The map~$\Phi$ commutes with simultaneous permutations of rows and columns
  and with entrywise field automorphisms.
  For an invertible diagonal matrix~$\Delta\colonequals\operatorname{diag}(\delta_1,\ldots,\delta_n)$,
  we have
  \begin{equation}\label{equation:normalization-diagonal-equivariance}
    \Phi(\Delta M\Delta^{-1})_{ij}
    =\left(\frac{\delta_i}{\delta_j}\right)^{2h-n}\Phi(M)_{ij}
    =\frac{\delta_i}{\delta_j}\Phi(M)_{ij},
  \end{equation}
  since~$2h-n=1$.
  Applying these equivariances to the identities~$(w_{\sigma(i),\sigma(j)})_{ij}=\mu\sigma(w)\mu^{-1}$ with~$\mu=\operatorname{diag}(\mu_1,\ldots,\mu_n)$
  supplied by~\eqref{equation:galois-descent-criterion},
  we obtain
  \begin{equation}\label{equation:normalized-element-descent}
    v_{\sigma(i),\sigma(j)}
    =\Phi(w)_{\sigma(i),\sigma(j)}
    =\Phi((w_{\sigma(i),\sigma(j)})_{ij})_{ij}
    =\frac{\mu_i}{\mu_j}\Phi(\sigma(w))_{ij}
    =\frac{\mu_i}{\mu_j}\sigma\bigl(\Phi(w)_{ij}\bigr)
    =\frac{\mu_i}{\mu_j}\sigma(v_{ij}).
  \end{equation}
  Thus~$v$ satisfies~\eqref{equation:galois-descent-criterion}, so~$v\in D$.
\end{proof}

\paragraph{Division algebras of degree~5}
From now on, assume~$n=5$.
For~$x\in D$, let~$s_j(x)\in F$ be the sum of its principal minors of size~$j$
in the fixed splitting representation.
In particular,~$s_1(x)=\operatorname{Trd}_{D/F}(x)$
and~$s_5(x)=\operatorname{Nrd}_{D/F}(x)$.
The reduced characteristic polynomial is
\begin{equation}\label{equation:reduced-characteristic-polynomial}
  \chi_x(T)
  \colonequals T^5-s_1(x)T^4+s_2(x)T^3-s_3(x)T^2+s_4(x)T-\operatorname{Nrd}_{D/F}(x).
\end{equation}
Our goal is to make the four intermediate coefficients
in~\eqref{equation:reduced-characteristic-polynomial} vanish for a nonscalar~$x$.
By Cayley--Hamilton, this will give~$x^5=\operatorname{Nrd}_{D/F}(x)\in F$,
so that we can apply Albert's cyclicity criterion as stated in~\cref{lemma:albert-cyclicity}.

\begin{remark}
  \label{remark:previous-vanishings}
  The literature provides the following partial vanishing results.
  \begin{enumerate}
    \item Rowen's normalization of Brauer factor sets yields~$0\neq y\in D$
      with~$\operatorname{Trd}_{D/F}(y)=\operatorname{Trd}_{D/F}(y^2)=0$
      \cite[Corollary~5]{MR0732118}.
      When~$\operatorname{char}F\neq2$, Newton's identities identify these conditions
      with~$s_1(y)=s_2(y)=0$.

    \item Rowen--Saltman construct~$0\neq y\in D$
      with~$\operatorname{Trd}_{D/F}(y)=\operatorname{Trd}_{D/F}(y^{-1})=0$
      \cite[Proposition~3.6]{MR1489907}.
      In degree~5, this gives~$s_1(y)=s_4(y)=0$ in every characteristic.
      Moreover, under a Galois-theoretic condition on~$K$,
      they also obtain~$s_2(y)=0$
      when~$\operatorname{char}F\neq2$
      \cite[Theorems~3.10 and~3.13]{MR1489907},
      leaving only~$s_3(y)$.
      This gives no improvement in degree~5
      \cite[page~447]{MR1489907}.
  \end{enumerate}
\end{remark}

In~\cref{lemma:first-three-coefficients} we will construct a two-dimensional~$F$-subspace~$W\subset K$
such that for every~$F$-basis~$a,b$ of~$W$,
the element~$x$ defined by~\eqref{equation:candidate-element}
satisfies~$s_1(x)=s_2(x)=s_3(x)=0$.
In~\cref{lemma:fourth-coefficient} we will choose a basis such that~$\operatorname{Trd}_{D/F}(x^{-1})=0$,
giving~$s_4(x)=0$ while keeping intact the first three vanishings.
Using principal minors instead of traces of powers makes both lemmas valid in every characteristic.

Fix~$v$ as in~\cref{lemma:normalized-element} and write~$[y,z]\colonequals yz-zy$.
We seek elements of the form
\begin{equation}\label{equation:candidate-element}
  x=x_{a,b}\colonequals[av,b/a]=(avb-bva)a^{-1},
\end{equation}
where~$a,b\in K$ are linearly independent over~$F$.
All entries of~$v$ are nonzero and~$a$,~$b$ correspond to diagonal matrices in the splitting representation.
Using this one sees that linear independence ensures~$x\neq0$.
Since~$K=F[u]$, the commutator space~$[K,D]=[u,D]$ is precisely the space of elements
represented by matrices with zero diagonal \cite[Remarks~3.2--3.4]{MR1489907}.
Our candidates lie in this space, so~$x\notin F$ and~$s_1(x)=0$.

The next lemma introduces the main idea of the proof.
It expresses~$s_3((arb-bra)a^{-1})$ in terms of an alternating trilinear form,
which we will use to choose the plane in~\cref{lemma:first-three-coefficients}.

\begin{lemma}
  \label{lemma:cubic-coefficient}
  Let~$r\in D$, and define an~$F$-trilinear form~$T_r$ on~$K$ by
  \begin{equation}\label{equation:alternating-trilinear-form}
    T_r(a,b,c)\colonequals\operatorname{Trd}_{D/F}\bigl([ar,br]cr\bigr)
    =\operatorname{Trd}_{D/F}\bigl((arb-bra)rcr\bigr).
  \end{equation}
  Then~$T_r$ is alternating.
  For~$a\in K^\times$ and~$b\in K$,
  the element~$z\colonequals[ar,b/a]=(arb-bra)a^{-1}$ satisfies
  \begin{equation}\label{equation:cubic-coefficient-identity}
    s_3(z)=-T_r(a,b,b^2/a).
  \end{equation}
\end{lemma}

\begin{proof}
  The cyclic invariance of the reduced trace shows that~$T_r$ vanishes whenever two arguments coincide,
  so~$T_r$ is alternating.
  Put~$t\colonequals b/a$.
  For~$d\in K$ (in particular,~$a,b,c,t$), write~$d_i$ for its image under the~$i$th embedding~$K\to E$.
  Then
  \begin{equation}\label{equation:cubic-matrix-entries}
    z_{ij}=\frac{a_i b_j-b_i a_j}{a_j}r_{ij}
    =a_i(t_j-t_i)r_{ij}
    \qquad (i,j=1,\ldots,5).
  \end{equation}
  Extend~$T_r$ to~$K\otimes_F E$, and let~$e_i$ be the diagonal matrix unit in position~$(i,i)$.
  Direct multiplication gives
  \begin{equation}\label{equation:trilinear-form-matrix-units}
    T_r(e_i,e_j,e_k)=r_{ij}r_{jk}r_{ki}-r_{ji}r_{ik}r_{kj}.
  \end{equation}
  Grouping the six orderings of each triple of distinct indices in the trilinear expansion gives
  \begin{equation}\label{equation:alternating-form-expansion}
    T_r(a,b,c)=\sum_{1\leq i<j<k\leq5}T_r(e_i,e_j,e_k)
    \det\begin{pmatrix}
      a_i&b_i&c_i\\
      a_j&b_j&c_j\\
      a_k&b_k&c_k
    \end{pmatrix}.
  \end{equation}

  Since~$z_{ii}=0$, only the two three-cycles contribute to each principal~$3\times3$ minor of~$z$,
  and both permutations have positive sign.
  Put~$\delta_{ijk}\colonequals(t_j-t_i)(t_k-t_i)(t_k-t_j)$.
  The products of the differences in the two cycles are~$-\delta_{ijk}$ and~$\delta_{ijk}$,
  respectively, so
  \begin{equation}\label{equation:cubic-principal-minor}
    z_{ij}z_{jk}z_{ki}+z_{ik}z_{kj}z_{ji}
    =-a_i a_j a_k\delta_{ijk}T_r(e_i,e_j,e_k).
  \end{equation}
  Since~$b_\ell=a_\ell t_\ell$, the Vandermonde determinant gives
  \begin{equation}\label{equation:cubic-vandermonde-determinant}
    \det\begin{pmatrix}
      a_i&b_i&a_i t_i^2\\
      a_j&b_j&a_j t_j^2\\
      a_k&b_k&a_k t_k^2
    \end{pmatrix}
    =a_i a_j a_k\det\begin{pmatrix}
      1&t_i&t_i^2\\
      1&t_j&t_j^2\\
      1&t_k&t_k^2
    \end{pmatrix}
    =a_i a_j a_k\delta_{ijk}.
  \end{equation}
  Summing the principal minors and using~\eqref{equation:alternating-form-expansion}
  gives~$s_3(z)=-T_r(a,b,at^2)=-T_r(a,b,b^2/a)$.
\end{proof}

\begin{lemma}
  \label{lemma:first-three-coefficients}
  With~$v$ as above, there exists a two-dimensional~$F$-subspace~$W\subset\ker\operatorname{Tr}_{K/F}$
  such that for every~$F$-basis~$a,b$ of~$W$,
  the element~$x\in D\setminus F$ defined by~\eqref{equation:candidate-element} satisfies
  \begin{equation}\label{equation:first-three-coefficients-vanishing}
    s_1(x)=s_2(x)=s_3(x)=0.
  \end{equation}
\end{lemma}

\begin{proof}
  By~\cref{lemma:cubic-coefficient}, the form~$T_v$ is alternating.
  Put~$H\colonequals\ker\operatorname{Tr}_{K/F}$.
  Since~$K/F$ is separable,~$\dim_F H=4$.
  Choose a nonzero alternating four-form~$\Omega$ on~$H$.
  Contraction with~$\Omega$ gives an isomorphism~$H\to\bigwedge^3 H^\vee$,
  so there exists a~$p\in H$ with~$T_v|_H=\Omega(p,-,-,-)$.
  Then~$T_v(p,H,H)=0$.
  If~$p=0$, then~$T_v|_H=0$ and we may and will replace~$p$ by any nonzero element of~$H$.

  Choose~$d_0\in K\setminus H$.
  The kernel of the linear functional~$q\mapsto T_v(p,q,d_0)$ on~$H$
  has dimension at least~3.
  Choose~$q$ in this kernel with~$q\notin Fp$.
  Since~$K=H\oplus Fd_0$, we have~$T_v(p,q,K)=0$.
  Thus~$W\colonequals Fp+Fq$ is a plane in~$H$ satisfying~$T_v(W,W,K)=0$.

  Take any~$F$-basis~$a,b$ of~$W$, and again put~$t\colonequals b/a$.
  Specializing~\eqref{equation:cubic-matrix-entries} to~$r=v$ gives~$x_{ij}=a_i(t_j-t_i)v_{ij}$.
  \begin{enumerate}[nosep]
    \item Its diagonal entries vanish, so~$s_1(x)=0$,
      as already observed before the proof of~\cref{lemma:cubic-coefficient}.

    \item Using~$v_{ij}v_{ji}=1$ and~$a,b\in H$, we obtain
      \begin{equation}\label{equation:second-coefficient-vanishing}
        s_2(x)=\sum_{i<j}a_i a_j(t_j-t_i)^2
        =\operatorname{Tr}_{K/F}(a)\operatorname{Tr}_{K/F}(at^2)-\operatorname{Tr}_{K/F}(b)^2=0
      \end{equation}
      since~$\operatorname{Tr}_{K/F}(a)=\operatorname{Tr}_{K/F}(b)=0$.
    \item Finally,~\cref{lemma:cubic-coefficient} gives
      \begin{equation}\label{equation:third-coefficient-vanishing}
        s_3(x)=-T_v(a,b,b^2/a)=0,
      \end{equation}
      because~$a,b\in W$ and~$b^2/a\in K$. \qedhere
  \end{enumerate}
\end{proof}

The next lemma adapts Haile's inverse-trace argument \cite[Proposition, part~(2)]{MR0972232}
to the family of bases of a fixed~$F$-plane.
Rowen--Saltman use the same kernel argument to obtain an element with vanishing inverse trace
in a nonzero left~$K$-subspace of~$[K,D]$ \cite[Proposition~3.6]{MR1489907}.
Instead, here we vary the denominator within~$W$ and adjust the other basis vector to keep the numerator fixed.

\begin{lemma}
  \label{lemma:fourth-coefficient}
  Let~$W\subset K$ be a two-dimensional~$F$-subspace.
  There exists an~$F$-basis~$a,b$ of~$W$
  for which the element~$x\in D\setminus F$ defined by~\eqref{equation:candidate-element} satisfies~$s_4(x)=0$.
\end{lemma}

\begin{proof}
  Fix an~$F$-basis~$p,q$ of~$W$, and put~$m\colonequals pvq-qvp$.
  By the linear independence of~$p$ and~$q$, we have~$m\neq0$ as before,
  so~$m$ is invertible in~$D$.
  The linear functional~$a\mapsto\operatorname{Trd}_{D/F}(am^{-1})$
  on the two-dimensional~$F$-vector space~$W$
  has a nonzero element~$a\colonequals\alpha p+\beta q$ in its kernel.
  Choose~$\gamma,\delta\in F$ such that~$\alpha\delta-\beta\gamma=1$,
  and put~$b\colonequals\gamma p+\delta q$.
  Then~$a,b$ form an~$F$-basis of~$W$, and
  \begin{equation}\label{equation:fixed-numerator}
    avb-bva=(\alpha\delta-\beta\gamma)m=m.
  \end{equation}
  Hence~$x=ma^{-1}$ and~$x^{-1}=am^{-1}$.
  Using the adjugate formula for the first equality
  and~$x^{-1}=am^{-1}$ for the second, we obtain
  \begin{equation}\label{equation:fourth-coefficient-inverse-trace}
    s_4(x)=\operatorname{Nrd}_{D/F}(x)\operatorname{Trd}_{D/F}(x^{-1})
    =\operatorname{Nrd}_{D/F}(x)\operatorname{Trd}_{D/F}(am^{-1})=0.
  \end{equation}
  The last equality holds because~$a$ was chosen in the kernel
  of the linear functional~$a\mapsto\operatorname{Trd}_{D/F}(am^{-1})$.
\end{proof}

\begin{proof}[Proof of~\cref{theorem:main}]
  Take~$W$ as in~\cref{lemma:first-three-coefficients},
  and choose an~$F$-basis~$a,b$ of~$W$ as in~\cref{lemma:fourth-coefficient}.
  Let~$x$ be as in~\eqref{equation:candidate-element}.
  Then~$x\in D\setminus F$ and~$s_1(x)=\cdots=s_4(x)=0$.
  By~\eqref{equation:reduced-characteristic-polynomial} and Cayley--Hamilton,
  we have~$x^5=\operatorname{Nrd}_{D/F}(x)\in F$,
  so that we can apply Albert's cyclicity criterion as stated in~\cref{lemma:albert-cyclicity}.
\end{proof}

\paragraph{Beyond degree 5}
Let~$D$ now have odd degree~$n\geq3$, and choose~$K$ and~$v$ as above.
For any plane~$W\subset\ker\operatorname{Tr}_{K/F}$,
the candidates~$x$ constructed from its bases satisfy~$s_1(x)=s_2(x)=0$.
As in the proof of~\cref{lemma:fourth-coefficient},
we can choose the basis to make~$\operatorname{Trd}_{D/F}(x^{-1})=0$
while keeping the numerator fixed.
Thus in every odd degree we obtain a nonscalar~$x$ with
\begin{equation}\label{equation:odd-degree-partial-vanishings}
  s_1(x)=s_2(x)=s_{n-1}(x)=0.
\end{equation}

The extra vanishing of~$s_3$ requires a suitable choice of plane.
In degree~7, put~$H\colonequals\ker\operatorname{Tr}_{K/F}$, which has dimension~6.
A plane~$W\subset H$ with~$T_v(W,W,K)=0$ exists exactly when some~$0\neq r\in H$
satisfies~$\operatorname{rank}T_v(r,-,-)\leq4$.
The kernel then has dimension at least~3,
so its intersection with~$H$ contains a plane through~$r$.
Draisma--Shaw identify this rank condition with a quadratic equation on~$H$
\cite[Theorem~3.2]{MR2653833}.
In degree~5 the corresponding equation is linear and has a nonzero solution.
In degree~7, finding a nonzero solution over~$F$ is an additional condition.

Even if such a plane is found, the proof is not yet complete.
It gives~$s_1(x)=s_2(x)=s_3(x)=0$ for every candidate constructed from a basis of~$W$.
For a fixed numerator~$m$, we have~$x^{-1}=am^{-1}$.
Using~$s_i(x)=\operatorname{Nrd}_{D/F}(x)s_{7-i}(x^{-1})$,
the three remaining conditions become
\begin{equation}\label{equation:degree-seven-remaining-conditions}
  \operatorname{Trd}_{D/F}(am^{-1})=s_2(am^{-1})=s_3(am^{-1})=0.
\end{equation}
These are linear, quadratic, and cubic equations on~$W$, respectively.
The linear argument guarantees a nonzero solution to the first equation,
but all three must hold at the same~$F$-rational point of~$\mathbf{P}(W)$.

\renewcommand*{\bibfont}{\small}
\printbibliography

\emph{Pieter Belmans}, \url{p.belmans@uu.nl},
Mathematical Institute, Utrecht University, Budapestlaan 6, 3584CD Utrecht, Netherlands

\emph{Michel Van den Bergh}, \url{michel.vandenbergh@uhasselt.be},
Universiteit Hasselt, Agoralaan, 3590 Diepenbeek, Belgium

\end{document}